\documentclass{amsart}
\usepackage[T1]{fontenc}
\usepackage{amsmath, amssymb, amsthm}
\usepackage{mathrsfs}
\usepackage{needspace}
\usepackage[colorlinks=true,linkcolor=blue,citecolor=blue,urlcolor=blue]{hyperref}

\numberwithin{equation}{section}
\newcommand{\N}{\mathbb{N}}
\newcommand{\Z}{\mathbb{Z}}
\newcommand{\R}{\mathbb{R}}
\newcommand{\C}{\mathbb{C}}
\newcommand{\PP}{\mathbb{P}}
\newcommand{\calN}{\mathcal N}
\newcommand{\Aalg}{\mathscr A}
\newcommand{\Balg}{\mathscr B}
\newcommand{\Elog}{\mathbb E^{\log}}
\newcommand{\dlog}{\overline d_{\log}}
\providecommand{\smashtimes}{\mathbin{\times\mkern-10.5mu\times}}
\newcommand{\dtimes}{d^{\smashtimes}}
\newcommand{\PB}{\mathrm{PB}_0^{\leq1}}

\theoremstyle{plain}
\newtheorem{theorem}{Theorem}[section]
\newtheorem{proposition}[theorem]{Proposition}
\newtheorem{lemma}[theorem]{Lemma}
\newtheorem{corollary}[theorem]{Corollary}
\theoremstyle{definition}
\newtheorem{question}[theorem]{Question}
\theoremstyle{remark}
\newtheorem{remark}[theorem]{Remark}

\title[Infinite sumsets with multiplicative patterns]{Infinite sumsets with multiplicative patterns}
\author{Jan Ku\'s}
\address{Mathematics Institute, University of Warwick, Coventry CV4 7AL,\newline United Kingdom}
\email{jankus493@gmail.com}
\date{December 10, 2026}
\hypersetup{
  pdftitle={Infinite sumsets with multiplicative patterns},
  pdfauthor={Jan Ku\'s},
  pdfkeywords={sum-product patterns, logarithmic density, upper Banach density, infinite sumsets, multiplicative density}
}

\begin{document}

\begin{abstract}
If $A\subset\mathbb{N}$ has positive upper logarithmic density,
$\ell\geq2$, and $r\in\mathbb{N}$, then there exist infinite sets
$X_1,\ldots,X_\ell\subset\mathbb{N}$ and finite sets $Y_i\subset X_i$
$(2\leq i\leq\ell)$ with $|Y_i|=r$ such that
\[
 X_1+\cdots+X_\ell-(\ell-1)\subset A
 \quad\text{and}\quad X_1Y_2\cdots Y_\ell\subset A.
\]
We prove a stronger statement allowing additional infinite summands and
unshifted variants under Richter's multiplicatively invariant density.
We also obtain infinite sumsets $X_1+\cdots+X_m\subset A$ with
$X_1\subset A$ and $xy^s\in A$ for all $x\in X_1$ and all $y$ in an
arbitrarily large finite subset of $X_2$, under a density hypothesis of
Richter and Tsinas.
\end{abstract}
\maketitle

\section{Introduction and main results}\label{sec:main-results}

For $A\subset\N$, write
\[
  \dlog(A):=\limsup_{N\to\infty}
  \frac{\sum_{\substack{n\leq N\\n\in A}}1/n}{\sum_{n\leq N}1/n}
\]
for its upper logarithmic density; when the limit exists, we call it the
logarithmic density of $A$. We also write
\[
  d^*(A):=\lim_{N\to\infty}\sup_{M\geq0}
  \frac{|A\cap\{M+1,\ldots,M+N\}|}{N}
\]
for its upper Banach density.

Moreira, Richter and Robertson proved that every set $A\subset\N$ with
$d^*(A)>0$ contains a sumset $B+C:=\{b+c:b\in B,\ c\in C\}$ of two infinite sets
\cite{MRR2019}, and Kra, Moreira, Richter and Robertson extended this to
sumsets $C_1+\cdots+C_m$ of $m$ infinite sets, for every $m\geq2$
\cite[Theorem~1.1]{KMRRInfiniteSumsets}. Since $\dlog(A)\leq d^*(A)$,
these results also apply to sets of positive upper logarithmic density.
We study when such infinite sumsets can also satisfy multiplicative
conditions.

In this direction, Kra, Moreira, Richter and Robertson asked
\cite[Question~5.4]{KMRRProblems} whether every set $A\subset\N$ of positive
upper logarithmic density contains infinite sets $B,C\subset\N$ satisfying
\[
  B+C\subset A,\qquad BC+1\subset A,
\]
where $BC:=\{bc:b\in B,\ c\in C\}$ and $E+t:=\{e+t:e\in E\}$ for
$E\subset\Z$ and $t\in\Z$; we also write $E-t:=E+(-t)$. The shift in the
product avoids elementary congruence obstructions to the unshifted pattern
$B+C\subset A$, $BC\subset A$; for instance, the set of odd numbers
contains no such pattern.

Richter proved \cite[Theorem~1.5]{RichterSumsProducts} that if
$Q\in\Z[y]$ satisfies $Q(1)=0$ and $A\subset\N$ has positive upper
logarithmic density, then there exist $x,y\geq2$ such that
\[
  x+Q(y)\in A,\qquad xy\in A.
\]
Since fixed translations preserve upper logarithmic density, applying this
result with $Q(y)=y-1$ to the set $\{n\in\N:n+1\in A\}$ gives
\[
  x+y\in A,\qquad xy+1\in A.
\]
Thus Richter's theorem settles the case of singletons $B=\{x\}$,
$C=\{y\}$, which had been asked earlier by Moreira (see the discussion of
\cite[Question~5.4]{KMRRProblems}).

Combining Richter's correlation estimate
\cite[Theorem~1.10]{RichterSumsProducts} with Bergelson's
intersectivity lemma \cite[Theorem~1.1]{Bergelson1985},
we obtain the following infinite triangular pattern.

\begin{theorem}\label{thm:main-triangular}
Let $A\subset\N$ satisfy $\dlog(A)>0$, and let $Q\in\Z[y]$ satisfy
$Q(1)=0$. Then there exist increasing sequences
\[
 x_1<x_2<\cdots,\qquad y_1<y_2<\cdots
\]
in $\N\setminus\{1\}$ such that
\[
 x_i+Q(y_j)\in A\quad\text{and}\quad x_i y_j\in A
 \qquad(1\leq j<i).
\]
\end{theorem}

Theorem~\ref{thm:main-triangular} follows from a finite-intersection
result (Proposition~\ref{prop:shifted-finite-intersections}), proved in
Section~\ref{sec:shifted-finite-intersections}. Iterating this result
and applying the infinite-sumset theorem of Kra, Moreira, Richter and
Robertson \cite[Theorem~1.1]{KMRRInfiniteSumsets} gives the following
result for sums of several infinite sets.

\begin{theorem}\label{thm:main-shifted-embedded}
Let $A\subset\N$ satisfy $\dlog(A)>0$. Let $m\geq2$, let
$2\leq\ell\leq m$, and let $r\in\N$. Then there exist
infinite sets
\[
 X_1,\ldots,X_m\subset\N
\]
and finite sets $Y_i\subset X_i$ $(2\leq i\leq\ell)$ with $|Y_i|=r$
such that
\begin{equation}\label{eq:main-shifted-embedded-sums}
  \sum_{i\in I}X_i-(|I|-1)\subset A
  \qquad(\{1,\ldots,\ell\}\subseteq I\subseteq\{1,\ldots,m\})
\end{equation}
and
\[
 X_1Y_2\cdots Y_\ell\subset A.
\]
\end{theorem}

In the special case $m=\ell$, the theorem gives infinite sets
$X_1,\ldots,X_\ell\subset\N$ and finite sets $Y_i\subset X_i$
$(2\leq i\leq\ell)$ of any prescribed common size such that
\[
 X_1+\cdots+X_\ell-(\ell-1)\subset A,
 \qquad X_1Y_2\cdots Y_\ell\subset A.
\]
Already when $m=\ell=2$, it is natural to ask whether the finite set $Y_2$
can be replaced by an infinite subset of $X_2$. While working on this
manuscript, we learned of the following example, due to Jovan Andreevski
(personal communication).

\begin{proposition}[Andreevski]\label{ex:shifted-obstruction}
There exists a set $A\subset\N$ of logarithmic density $1/5$ for which
there are no infinite sets $X,Y\subset\N$ satisfying
\[
 X+Y-1\subset A,\qquad XY\subset A.
\]
\end{proposition}

The construction and proof are given in Section~\ref{sec:andreevski}.
Proposition~\ref{ex:shifted-obstruction} shows that, even when $m=\ell=2$,
the finite set $Y_2$ in Theorem~\ref{thm:main-shifted-embedded} cannot in
general be replaced by an infinite subset of $X_2$. Replacing the set $A$
of Proposition~\ref{ex:shifted-obstruction} by $A+1$ gives a negative
answer to \cite[Question~5.4]{KMRRProblems}. Li and Su independently
answered this question negatively \cite[Theorem~14.9]{LiSu2026}: they
construct a single set $A$ of positive logarithmic density such that, for
every pair of integers $t_1,t_2$, there are no infinite sets $B,C\subset\N$
with
\[
 B+C+t_1\subset A,\qquad BC+t_2\subset A.
\]

On the positive side, applying the case $m=\ell=2$ of
Theorem~\ref{thm:main-shifted-embedded} to the set
$\{n\in\N:n+1\in E\}$, we obtain, for every set $E\subset\N$ of positive
upper logarithmic density and every $r\in\N$, infinite sets
$X_1,X_2\subset\N$ and a set $Y_2\subset X_2$ with $|Y_2|=r$ such that
\[
 X_1+X_2\subset E,\qquad X_1Y_2+1\subset E.
\]

This leaves the following intermediate question.

\begin{question}\label{ques:intermediate-pattern}
Does every set $A\subset\N$ of positive upper logarithmic density
contain increasing sequences $(x_i)$ and $(y_j)$ such that
\[
 x_i+y_j-1\in A\quad(1\leq j<i),
 \qquad x_iy_j\in A\quad(i,j\geq1)?
\]
\end{question}

Theorem~\ref{thm:main-triangular}, with $Q(y)=y-1$, gives the additive
condition together with the product condition for $j<i$. The
constructions above exclude a full shifted sumset together with a full
product set, but, as Remark~\ref{rem:intermediate} shows, the set of
Proposition~\ref{ex:shifted-obstruction} does not exclude the pattern above.

\subsection{Unshifted results}

Given positive integers $N_1<N_2<\cdots$, we write
$\calN=([N_s])_{s\geq1}$, and for
$f:\N\to\C$ bounded we set
\[
 \Elog_{n\in\calN}f(n):=\lim_{s\to\infty}
 \frac{\sum_{n\leq N_s}f(n)/n}{\sum_{n\leq N_s}1/n},
\]
whenever the limit exists. Richter introduced a multiplicatively invariant
density adapted to the unshifted pattern $\{x+y,xy\}$
\cite[Equation~(1.3)]{RichterSumsProducts}. For $A\subset\N$, define
\[
 \dtimes(A):=\sup_{\calN}\liminf_{a\to\infty}
 \sup_{m\in a\N}\Elog_{n\in\calN}1_A(mn),
\]
where the supremum is over all $\calN=([N_s])_{s\geq1}$
for which the displayed logarithmic averages exist for every $m\in\N$.
Here the limit inferior is taken with respect to divisibility: for a
function $g$ on $\N$, the notation means
$\liminf_{a\to\infty}g(a)=\sup_{q\in\N}\inf_{a\in q\N}g(a)$.

\begin{theorem}\label{thm:main-unshifted-embedded}
Let $A\subset\N$ satisfy $\dtimes(A)>0$. Let $m\geq2$ and
$2\leq\ell\leq m$, and assume that $\ell=2$ or $\ell<m$.
Let $r\in\N$. Then there exist infinite sets
$X_1,\ldots,X_m\subset\N$ and finite sets
$Y_i\subset X_i$ $(2\leq i\leq\ell)$ with $|Y_i|=r$ such that
\[
 X_1+\cdots+X_m\subset A
\]
and
\[
 X_1Y_2\cdots Y_\ell\subset A.
\]
\end{theorem}

The restriction on $\ell$ comes from the proof: when $\ell\geq3$, the
argument produces a shift $-(\ell-2)$ in the sumset inclusion, which we
absorb into one of the sets $X_{\ell+1},\ldots,X_m$; see
Remark~\ref{rem:unshifted-limitations}. We do not know whether
Theorem~\ref{thm:main-unshifted-embedded} holds when $m=\ell\geq3$.

The proof of Theorem~\ref{thm:main-unshifted-embedded} is analogous to
the shifted case, starting from Richter's correlation estimate for the
unshifted pattern \cite[Theorem~1.11]{RichterSumsProducts}. This also
yields an unshifted analogue of Proposition~\ref{prop:shifted-finite-intersections}
(Proposition~\ref{prop:unshifted-finite-intersections}), from which we
deduce the following triangular corollary.

\begin{corollary}\label{cor:main-unshifted-triangular}
Let $A\subset\N$ satisfy $\dtimes(A)>0$. Then there exist increasing
sequences $x_1<x_2<\cdots$ and $y_1<y_2<\cdots$ in $\N$ such that
\[
 x_i+y_j\in A\quad\text{and}\quad x_iy_j\in A
 \qquad(1\leq j<i).
\]
\end{corollary}

In the finite-colouring setting, Bowen proved
\cite[Corollary~1.3]{BowenComposite} that every finite colouring of
$\N$ and every $r\in\N$ admit an infinite set $X_1$ and a finite
set $Y_2$ with $|Y_2|=r$ such that $(X_1+Y_2)\cup X_1Y_2$ is
monochromatic. Since $\dtimes$ is subadditive and $\dtimes(\N)=1$
\cite[Section~1.1]{RichterSumsProducts}, every finite colouring has a
colour class of positive $\dtimes$-density. The case $m=\ell=2$ of
Theorem~\ref{thm:main-unshifted-embedded} strengthens Bowen's conclusion:
we can take $Y_2\subset X_2$ for an infinite set $X_2$ such that
$(X_1+X_2)\cup X_1Y_2$ is monochromatic.

When the limit $d(A):=\lim_{N\to\infty}|A\cap[N]|/N$ exists,
we call it the natural density of $A$. Richter showed that
$\dtimes(A)>0$ for sets of positive natural density that are evenly
distributed across all residue classes
\cite[Section~1.1]{RichterSumsProducts}. For sets with natural density,
this condition is equivalent to aperiodicity in the sense of Kra, Moreira,
Richter and Robertson \cite[Section~5.1]{KMRRProblems}. Thus
Theorem~\ref{thm:main-unshifted-embedded} applies to aperiodic sets of
positive natural density and gives the stated sum-product patterns with
finite sets $Y_2,\ldots,Y_\ell$ of any prescribed sizes. Li and Su
\cite[Proposition~14.7 and Theorem~14.9]{LiSu2026} constructed an aperiodic set of positive lower density without the
corresponding pattern involving two infinite sets. Their example has no
natural density; as they note \cite[Remark~14.11]{LiSu2026}, this leaves
the following case of \cite[Question~5.2]{KMRRProblems} open.

\begin{question}\label{ques:aperiodic-natural-density}
Does every aperiodic set $A\subset\N$ of positive natural density
contain infinite sets $B,C\subset\N$ such that
\[
  B+C\subset A,\qquad BC\subset A?
\]
\end{question}

\subsection{Three-point patterns}

Richter and Tsinas \cite[Theorem~1.1]{RichterTsinas2026} constructed,
for fixed $k,s\in\N$, a subadditive density on $\N$ such that every set of
positive density contains the pattern $\{x,x+P(y),xy^s\}$ for every
$P\in\Z[y]$ of degree $k$ with $P(0)=0$. For $P(y)=y$ and $s=1$, this is a
density version of Moreira's theorem that $\{x,x+y,xy\}$ is partition
regular \cite{Moreira2017}. We show that their correlation estimate
\cite[Proposition~4.1]{RichterTsinas2026} also yields an infinite-sumset
result analogous to the case $\ell=2$ of
Theorem~\ref{thm:main-unshifted-embedded}.

We recall the density of Richter and Tsinas
\cite[Definitions~1.3--1.7]{RichterTsinas2026} in the case $k=1$, which
is the case we need. Let $\ell^\infty(\N)$ denote the $C^*$-algebra of
bounded complex-valued functions on $\N$. A \emph{shift-invariant mean} on
$\ell^\infty(\N)$ is a positive linear functional $\nu$ satisfying
$\nu(1)=1$ and $\nu(f(\cdot+1))=\nu(f)$ for every $f\in\ell^\infty(\N)$.
Such a mean is \emph{ergodic} if it is an extreme point of the set of
shift-invariant means. Fix $s\in\N$ and shift-invariant means
$\beta,\gamma$, with $\beta$ ergodic. For a polynomial Bohr$_0$ set
$B$ of degree at most one, let
\[
 \gamma_B(f):=\frac{\gamma(1_Bf)}{\gamma(1_B)}.
\]
Richter and Tsinas show that $\gamma(1_B)>0$
\cite[Remark~1.6]{RichterTsinas2026}. We write $\PB$ for the family of
such sets. The definition of these sets and of the limit superior over
$\PB$ is recalled in Section~\ref{sec:three-point-proof}.

For $A\subset\N$, define
\[
 d^\diamond(A):=\limsup_{B\in\PB}
 \gamma_B\bigl(t\mapsto\beta(n\mapsto 1_A(t^s n))\bigr).
\]
We suppress the dependence of $d^\diamond$ on $s$, $\beta$ and $\gamma$
from the notation.

\begin{theorem}\label{thm:main-three-point-embedded}
Let $A\subset\N$ satisfy $d^\diamond(A)>0$, where $s\in\N$ is the
exponent fixed in the definition of $d^\diamond$.
For every $m\geq2$ and $r\in\N$, there exist infinite sets
$X_1,\ldots,X_m\subset\N$ and a finite set $Y_2\subset X_2$,
with $|Y_2|=r$, such that
\[
 X_1\subset A,\qquad X_1+\cdots+X_m\subset A,
\]
and
\[
 \{xy^s:x\in X_1,\ y\in Y_2\}\subset A.
\]
\end{theorem}

Compared with Theorem~\ref{thm:main-unshifted-embedded}, this result
also gives $X_1\subset A$ and allows products $xy^s$, but uses
a different density hypothesis. The proof uses the
three-point correlations of Richter and Tsinas
\cite[Proposition~4.1]{RichterTsinas2026} to obtain a set of positive
upper Banach density satisfying the required finite intersections.
We then apply the infinite-sumset theorem as before.

Section~\ref{sec:aux-tools} collects the preliminary results.
Sections~\ref{sec:shifted-finite-intersections} and~\ref{sec:shifted-embedded}
prove the shifted results, Section~\ref{sec:andreevski} gives the
counterexample, and Sections~\ref{sec:unshifted-proof}
and~\ref{sec:three-point-proof} prove the unshifted and three-point
results, respectively.

\subsection*{Notation}
We write $\N=\{1,2,3,\ldots\}$; $\Z$, $\R$, $\C$ denote the
integers, real and complex numbers, and $\PP$ the primes. We use
$[N]:=\{1,\ldots,N\}$ for $N\in\N$. For $E\subset\Z$, let $1_E$
denote its indicator function and $|E|$ its cardinality. For a finite
nonempty set $F\subset\N$ and $f:F\to\C$, write
\[
 \mathbb E_{n\in F}f(n):=\frac1{|F|}\sum_{n\in F}f(n),
 \qquad
 \Elog_{n\in F}f(n):=\frac{\sum_{n\in F}f(n)/n}{\sum_{n\in F}1/n}.
\]
\section{Preliminaries}\label{sec:aux-tools}

We use the following theorem of Kra, Moreira, Richter and Robertson
\cite[Theorem~1.1]{KMRRInfiniteSumsets}.

\begin{theorem}\label{thm:infinite-sumset-input}
Let $D\subset\N$ have positive upper Banach density, and let $m\in\N$.  Then there exist infinite sets $C_1,\ldots,C_m\subset\N$ such that
\[
  C_1+\cdots+C_m\subset D.
\]
\end{theorem}

We use Bergelson's intersectivity lemma in the following form
\cite[Lemma~2.3]{MRR2019}. See also \cite[Theorem~1.1]{Bergelson1985}.

\begin{lemma}[Bergelson's intersectivity lemma]\label{lem:bergelson-intersections}
Let $(\Omega,\mu)$ be a probability space, and let $(E_i)_{i\geq1}$ be
measurable sets. Suppose that there exists $\varepsilon>0$ such that
\[
  \mu(E_i)\geq\varepsilon\qquad\text{for every }i\in\N.
\]
Then there is an injective map $\pi:\N\to\N$ such that
\[
  \mu(E_{\pi(1)}\cap\cdots\cap E_{\pi(r)})>0
\]
for every $r\in\N$. Equivalently, if $I=\pi(\N)$, then every finite
nonempty intersection of the sets $E_i$, $i\in I$, has positive measure.
\end{lemma}

We use the lemma only through the following $C^*$-algebra formulation.
Recall that a linear functional $\Lambda$ on a $C^*$-algebra is positive if
$\Lambda(f^*f)\geq0$ for every $f$, and that an element $e$ is idempotent
if $e^2=e$.

\begin{lemma}\label{lem:functional-finite-intersection}
Let $\Aalg$ be a commutative unital $C^*$-algebra, let $\Lambda$ be a
positive linear functional on $\Aalg$ with $\Lambda(1)=1$, and let
$(e_i)_{i\geq1}$ be idempotents in $\Aalg$ satisfying
\[
  \inf_{i\geq1}\Lambda(e_i)>0.
\]
Then there is an infinite set $I\subset\N$ such that
\[
  \Lambda\left(\prod_{i\in F}e_i\right)>0
\]
for every finite nonempty $F\subset I$.
\end{lemma}

\begin{proof}
By the Gelfand representation theorem \cite[Theorem~2.1.10]{MurphyCStar},
there exist a compact Hausdorff space $\Omega$ and an isometric
$*$-isomorphism $\Gamma:\Aalg\to C(\Omega)$ (the Gelfand transform).
The functional $\Lambda\circ\Gamma^{-1}$ is positive on $C(\Omega)$ and
takes the value $1$ at the constant function $1$, so by the Riesz
representation theorem \cite[Theorem~2.14]{RudinRCA} there is a Borel
probability measure $\mu$ on $\Omega$ such that
\[
 \Lambda(f)=\int_\Omega\Gamma(f)\,d\mu\qquad(f\in\Aalg).
\]
Since $\Gamma$ preserves products, $\Gamma(e_i)^2=\Gamma(e_i)$, so the
continuous function $\Gamma(e_i)$ takes only the values $0$ and $1$.
Hence $\Gamma(e_i)=1_{E_i}$ for a clopen set $E_i\subset\Omega$, and
\[
 \mu(E_i)=\Lambda(e_i)\geq\inf_{j\geq1}\Lambda(e_j)>0.
\]
Let $I$ be the infinite set given by
Lemma~\ref{lem:bergelson-intersections}. For every finite nonempty
$F\subset I$,
\[
 \Lambda\left(\prod_{i\in F}e_i\right)
 =\mu\left(\bigcap_{i\in F}E_i\right)>0.\qedhere
\]
\end{proof}

\begin{lemma}\label{lem:log-to-banach}
Let $D\subset\N$, and suppose that $\Elog_{n\in\calN}1_D(n)$ exists and is positive for some $\calN=([N_s])_{s\geq1}$. Then $D$ has positive upper logarithmic density and positive upper Banach density.  Moreover, for every $u\in\N$, the dilate $uD:=\{un:n\in D\}$ has positive upper logarithmic density and positive upper Banach density.
\end{lemma}

\begin{proof}
The first assertion follows from the definition of upper logarithmic density and the inequality $\dlog(D)\leq d^*(D)$ recalled in Section~\ref{sec:main-results}.

Let $u\in\N$. For every $s$,
\[
  \Elog_{m\in[uN_s]}1_{uD}(m)
  =\frac{\sum_{n\leq N_s}1_D(n)/(un)}{\sum_{m\leq uN_s}1/m}
  =\frac1u\frac{\sum_{n\leq N_s}1_D(n)/n}{\sum_{m\leq uN_s}1/m}.
\]
Since $\sum_{m\leq uN_s}1/m\sim\sum_{n\leq N_s}1/n$, this tends to
$u^{-1}\Elog_{n\in\calN}1_D(n)>0$ as $s\to\infty$.  Thus $uD$ has positive upper logarithmic density, and hence positive upper Banach density by the first part.
\end{proof}

We also recall the terminology and notation of
\cite[Definition~1.9]{RichterSumsProducts} used below. For $W\in\N$, let
\[
 P_W:=\{p\in\PP:p\equiv1\pmod W\},
\]
and let $P_W^{*k}$ denote the set of products $p_1\cdots p_k$ of $k$ (not
necessarily distinct) elements $p_1,\ldots,p_k\in P_W$.
For $a\in\N$ and $b\in\Z$, write $\sigma_a(n)=an$ and
$\tau_b(n)=n+b$. Let $\ell^\infty(\Z)$ denote the $C^*$-algebra of
bounded complex-valued functions on $\Z$. A unital $C^*$-subalgebra
$\Aalg\subset\ell^\infty(\Z)$ is separable if it has a countable
norm-dense subset, and is affinely invariant if
$f\circ\sigma_a,f\circ\tau_b\in\Aalg$ whenever $f\in\Aalg$, $a\in\N$ and
$b\in\Z$. It admits logarithmic averages along $\calN=([N_s])_{s\geq1}$ if
$\Elog_{n\in\calN}f(n)=\lim_{s\to\infty}\Elog_{n\in[N_s]}f(n)$
exists for every $f\in\Aalg$. Given an increasing sequence
$M_1<M_2<\cdots$ and $W\in\N$, we say that such an $\Aalg$ admits
iterated affine correlations along $(P_W\cap[M_t])_{t\geq1}$ if, for every
$f,g\in\Aalg$, $a,k\in\N$, and $R\in\Z[y]$, the ordered iterated limit
\[
 \lim_{t_k\to\infty}\Elog_{p_k\in P_W\cap[M_{t_k}]}
 \cdots\lim_{t_1\to\infty}\Elog_{p_1\in P_W\cap[M_{t_1}]}
 \Elog_{n\in\calN}f(an+R(p_1\cdots p_k))g(p_1\cdots p_kn)
\]
exists.

For a fixed increasing sequence $M_1<M_2<\cdots$ and
a bounded function $H$ on $P_W^{*k}$, set
\begin{equation}\label{eq:prime-product-average}
 \Elog_{p\in P_W^{*k}}H(p)
 :=\lim_{t_k\to\infty}\Elog_{p_k\in P_W\cap[M_{t_k}]}
 \cdots\lim_{t_1\to\infty}\Elog_{p_1\in P_W\cap[M_{t_1}]}
 H(p_1\cdots p_k),
\end{equation}
whenever the iterated limit exists. The notation in
\eqref{eq:prime-product-average} depends on the chosen sequence
$(M_t)_{t\geq1}$. We choose this sequence separately in each application,
by diagonalization, after fixing the relevant $C^*$-algebra and
logarithmic averaging sequence. When $W=1$, we write $\PP^{*k}$ instead of $P_1^{*k}$.

\begin{lemma}\label{lem:positive-average-extraction}
Let $W,k\in\N$, and let $H:P_W^{*k}\to[0,1]$ be a function for which the ordered iterated logarithmic average $\Elog_{p\in P_W^{*k}}H(p)$, defined as in \eqref{eq:prime-product-average}, exists and is positive.  Then there are $\eta>0$ and infinitely many $y\in P_W^{*k}$ such that $H(y)\geq\eta$.
\end{lemma}

\begin{proof}
First let $S\subset P_W^{*k}$ be finite, and let $S'$ be the finite set
of primes dividing some element of $S$. If $p_1\cdots p_k\in S$, then
$p_1\in S'$. Since $\sum_{p\in P_W}1/p=\infty$ by Dirichlet's theorem on
primes in arithmetic progressions,
$\Elog_{p_1\in P_W\cap[M_t]}1_{S'}(p_1)\to0$ as $t\to\infty$. Hence the
innermost limit in \eqref{eq:prime-product-average} applied to $H=1_S$
is zero for every $p_2,\ldots,p_k$, and therefore
\[
 \Elog_{p\in P_W^{*k}}1_S(p)=0.
\]
If the conclusion failed, then for every $\eta>0$ the set
\[
 S_\eta:=\{y\in P_W^{*k}:H(y)\geq\eta\}
\]
would be finite. Since
\[
 H\leq\eta+1_{S_\eta},
\]
taking ordered iterated logarithmic averages gives
\[
 \Elog_{p\in P_W^{*k}}H(p)\leq\eta.
\]
As $\eta>0$ is arbitrary, the average must be zero, a contradiction.
\end{proof}

\Needspace{12\baselineskip}
\section{Finite intersections from Richter's correlation estimate}
\label{sec:shifted-finite-intersections}

We will apply Richter's correlation estimate
\cite[Theorem~1.10]{RichterSumsProducts} to the functions
\[
 n\longmapsto 1_A(n+Q(y))1_A(ny).
\]
For this we need a common logarithmic averaging sequence along which these
functions have averages, as well as the iterated prime averages appearing
in Richter's theorem. These can be arranged by passing to suitable
subsequences. Richter's theorem will then give a positive average of the
correlations over the parameters $y$, and Bergelson's lemma will allow us
to choose infinitely many values of $y$ for which every finite intersection
has positive logarithmic average.

\begin{proposition}\label{prop:shifted-finite-intersections}
Let $A\subset\N$ satisfy $\dlog(A)>0$, and let $Q\in\Z[y]$ satisfy
$Q(1)=0$. Then there is an infinite set $\mathcal Y\subset\N\setminus\{1\}$
such that, for every finite nonempty $F\subset\mathcal Y$,
\[
 \dlog\left(\bigcap_{y\in F}
 \{n\in\N:n+Q(y)\in A\text{ and }ny\in A\}\right)>0.
\]
\end{proposition}

\begin{proof}
Choose $\calN=([N_s])_{s\geq1}$ such that
\begin{equation}\label{eq:realize-log-density}
 \Elog_{n\in\calN}1_A(n)=\dlog(A)>0.
\end{equation}
Extend $1_A$ by zero outside $\N$, and let $\Aalg\subset\ell^\infty(\Z)$
be the smallest unital affinely invariant $C^*$-subalgebra containing $1_A$.
This algebra is separable, since it is generated by the countable family
of functions $n\mapsto1_A(an+b)$ with $a\in\N$ and $b\in\Z$. As in Richter's proof of
\cite[Theorem~1.5]{RichterSumsProducts} from
\cite[Theorem~1.10]{RichterSumsProducts}, we may pass
to a subsequence of $\calN$ along which every function in $\Aalg$
has a logarithmic average. In particular, \eqref{eq:realize-log-density}
is preserved.

A second diagonal argument gives an increasing sequence $M_1<M_2<\cdots$
such that $\Aalg$ admits the iterated affine correlations required in
\cite[Definition~1.9 and Theorem~1.10]{RichterSumsProducts} along
$(P_W\cap[M_t])_{t\geq1}$ for every $W\in\N$.

Choose $0<\varepsilon<\dlog(A)^2$. By
\cite[Theorem~1.10]{RichterSumsProducts}, for some $W,k\in\N$ we have
\[
 \Elog_{p\in P_W^{*k}}\Elog_{n\in\calN}
 1_A(n+Q(p))1_A(pn)\geq\dlog(A)^2-\varepsilon>0.
\]
For $y\in P_W^{*k}$, define
\[
 \rho(y):=\Elog_{n\in\calN}1_A(n+Q(y))1_A(ny).
\]
By Lemma~\ref{lem:positive-average-extraction}, applied to $\rho$, there
are $\eta>0$ and infinitely many $y\in P_W^{*k}$ with
$\rho(y)\geq\eta$.

Let
\[
 \Lambda(f):=\Elog_{n\in\calN}f(n)\qquad(f\in\Aalg).
\]
The functional $\Lambda$ is positive and satisfies $\Lambda(1)=1$.
Let $y_1,y_2,\ldots$ be distinct elements of $P_W^{*k}$ such that
$\rho(y_i)\geq\eta$ for every $i\geq1$. Put
\[
 e_i(n):=1_A(n+Q(y_i))1_A(ny_i).
\]
The functions $e_i$ are idempotents in $\Aalg$, and
$\Lambda(e_i)=\rho(y_i)\geq\eta$. By
Lemma~\ref{lem:functional-finite-intersection}, there is an infinite set
$I\subset\N$ such that
\[
 \Lambda\left(\prod_{i\in F}e_i\right)>0
\]
for every finite nonempty $F\subset I$. Setting
$\mathcal Y:=\{y_i:i\in I\}$ gives, for every finite nonempty
$F\subset\mathcal Y$,
\[
 \Elog_{n\in\calN}\prod_{y\in F}
 1_A(n+Q(y))1_A(ny)>0.
\]
Thus each corresponding intersection has positive upper logarithmic
density. Since $\mathcal Y\subset P_W^{*k}$, all its elements are at
least $2$, as required.
\end{proof}

\begin{proof}[Proof of Theorem~\ref{thm:main-triangular}]
Let $\mathcal Y=\{y_1<y_2<\cdots\}$ be given by
Proposition~\ref{prop:shifted-finite-intersections}. Put $S_0:=\N$ and, for
$k\geq1$,
\[
 S_k:=\bigcap_{j=1}^k
 \{x\in\N:x+Q(y_j)\in A\text{ and }xy_j\in A\}.
\]
Each $S_k$ has positive upper logarithmic density, hence is infinite.
Choose $x_1\in S_0$ with $x_1\geq2$ and then, recursively,
$x_i\in S_{i-1}$ with $x_i>x_{i-1}$ for $i\geq2$. Then, whenever $j<i$,
\[
 x_i+Q(y_j)\in A\quad\text{and}\quad x_i y_j\in A.\qedhere
\]
\end{proof}

\section{Proof of Theorem~\ref{thm:main-shifted-embedded}}\label{sec:shifted-embedded}

Repeatedly applying Proposition~\ref{prop:shifted-finite-intersections} with
$Q(y)=y-1$ gives finite sets $F_1,\ldots,F_q$ and leaves a set of
positive upper logarithmic density at every step. We record the result
in the following lemma.

\begin{lemma}\label{lem:shifted-depth}
Let $B\subset\N$ satisfy $\dlog(B)>0$. For every $q\in\N$ and
$r_1,\ldots,r_q\in\N$, there exist a set $B_0\subset\N$ with
$\dlog(B_0)>0$ and finite sets $F_1,\ldots,F_q\subset\N$, with
$|F_i|=r_i$, such that
\[
 B_0+F_1+\cdots+F_q-q\subset B
 \qquad\text{and}\qquad
 B_0F_1\cdots F_q\subset B.
\]
\end{lemma}

\begin{proof}
By Proposition~\ref{prop:shifted-finite-intersections} with $Q(y)=y-1$,
for every set $D\subset\N$ of positive upper logarithmic density and
$r\in\N$, there exist a set $D'\subset\N$ of positive upper logarithmic
density and a finite set $F\subset\N$ with $|F|=r$ such that
\[
 D'+F-1\subset D,\qquad D'F\subset D.
\]
We prove the lemma by induction on $q$. The case $q=1$ is the
preceding observation.

Suppose $q\geq2$. Apply the observation to $B$ with $r=r_1$
to obtain a set $D$ of positive upper logarithmic density and a
finite set $F_1$ with $|F_1|=r_1$ such that
\[
 D+F_1-1\subset B,\qquad DF_1\subset B.
\]
By the induction hypothesis applied to $D$, there exist a set
$B_0$ of positive upper logarithmic density and finite sets
$F_2,\ldots,F_q$, with $|F_i|=r_i$, such that
\[
 B_0+F_2+\cdots+F_q-(q-1)\subset D
\]
and
\[
 B_0F_2\cdots F_q\subset D.
\]
It follows that
\[
 B_0+F_1+\cdots+F_q-q\subset D+F_1-1\subset B
\]
and
\[
 B_0F_1\cdots F_q\subset DF_1\subset B.\qedhere
\]
\end{proof}

\begin{proof}[Proof of Theorem~\ref{thm:main-shifted-embedded}]
Apply Lemma~\ref{lem:shifted-depth} to $A$ with
$q=\ell-1$ and all sizes equal to $r$, indexing the resulting finite
sets as $F_2,\ldots,F_\ell$. This gives a set
$B_0\subset\N$ with $\dlog(B_0)>0$ and finite sets
$F_2,\ldots,F_\ell\subset\N$,
with $|F_i|=r$, such that
\begin{equation}\label{eq:shifted-base-inclusions}
 B_0+F_2+\cdots+F_\ell-(\ell-1)\subset A,
 \qquad B_0F_2\cdots F_\ell\subset A.
\end{equation}
Since $B_0$ has positive upper Banach density,
the infinite-sumset theorem
(Theorem~\ref{thm:infinite-sumset-input}) gives infinite sets
$C_1,\ldots,C_m\subset\N$ such that
\begin{equation}\label{eq:C-sum-inside-B0}
 C_1+\cdots+C_m\subset B_0.
\end{equation}

Choose $c_i\in C_i$ for $2\le i\le m$, and set
\[
 X_1:=C_1+\sum_{i=2}^m c_i,
 \qquad
 X_i:=\begin{cases}
  (F_i+C_i-c_i)\cap\N,&2\le i\le\ell,\\
  (1+C_i-c_i)\cap\N,&\ell<i\le m.
 \end{cases}
\]
For $2\le i\le\ell$, let $Y_i:=F_i$. Since $c_i\in C_i$,
we have $Y_i\subset X_i$. All the sets $X_i$ are infinite,
since the $C_i$ are infinite.

Let $I$ satisfy $\{1,\ldots,\ell\}\subseteq I\subseteq\{1,\ldots,m\}$.
For $2\le i\le m$, put $D_i:=C_i$ if $i\in I$ and
$D_i:=\{c_i\}$ otherwise. Expanding the definitions of the $X_i$,
and cancelling the $+1$ shifts contributed by the indices $i>\ell$
in $I$, gives
\[
 \begin{aligned}
 \sum_{i\in I}X_i-(|I|-1)
 &\subset \left(C_1+\sum_{i=2}^m D_i\right)
       +F_2+\cdots+F_\ell-(\ell-1)\\
 &\subset B_0+F_2+\cdots+F_\ell-(\ell-1)
 \subset A,
 \end{aligned}
\]
where we used \eqref{eq:C-sum-inside-B0} and then
\eqref{eq:shifted-base-inclusions}.
This proves \eqref{eq:main-shifted-embedded-sums}. Finally,
$X_1\subset C_1+\cdots+C_m\subset B_0$, so by
\eqref{eq:shifted-base-inclusions},
\[
 X_1Y_2\cdots Y_\ell\subset B_0F_2\cdots F_\ell\subset A.\qedhere
\]
\end{proof}

\section{A counterexample}\label{sec:andreevski}

For $x\in\R$, write $\{x\}=x-\lfloor x\rfloor$ for its fractional part.
We identify $[0,1)$ with $\R/\Z$.

\begin{proof}[Proof of Proposition~\ref{ex:shifted-obstruction}]
Let
\[
 J:=\left[\frac25,\frac35\right]\subset[0,1)=\R/\Z,\qquad
 A:=\{n\in\N:\{\log_2n\}\in J\}.
\]
Then $A$ has logarithmic density $1/5$. Indeed, on each dyadic interval,
\[
 \sum_{\substack{2^k\leq n<2^{k+1}\\n\in A}}\frac1n
 =\sum_{2^{k+2/5}\leq n\leq2^{k+3/5}}\frac1n
 =\frac15\log2+O(2^{-k}).
\]
Summing over the complete dyadic intervals, with the final incomplete
interval contributing $O(1)$, gives logarithmic density $1/5$.

Suppose that $x_1<x_2<\cdots$ and $y_1<y_2<\cdots$ satisfy
$x_i+y_j-1\in A$ for all $i,j\in\N$. Fixing $y_1$ and letting
$i\to\infty$ shows that every limit point of the sequence
$(\{\log_2x_i\})_{i\geq1}$ in $\R/\Z$ lies in $J$, since
\[
 \log_2(x_i+y_1-1)-\log_2x_i\longrightarrow0.
\]
Similarly, every limit point of $(\{\log_2y_j\})_{j\geq1}$ lies in $J$.
If for every $k$ there were $i,j\geq k$ with $x_iy_j\in A$,
we could choose $i_k,j_k\geq k$ with $x_{i_k}y_{j_k}\in A$ and,
after passing to a subsequence,
\[
 \{\log_2x_{i_k}\}\longrightarrow\alpha\in J,\qquad
 \{\log_2y_{j_k}\}\longrightarrow\beta\in J.
\]
Since $x_{i_k}y_{j_k}\in A$, we would also have $\alpha+\beta\in J$
in $\R/\Z$. This is impossible because
\[
 (J+J)\cap J=\varnothing.
\]
Consequently there is $K\in\N$ such that
\[
 x_iy_j\notin A\qquad(i,j\geq K).
\]
In particular, there are no infinite sets $X,Y\subset\N$ satisfying both
\[
 X+Y-1\subset A\qquad\text{and}\qquad XY\subset A.\qedhere
\]
\end{proof}

For the set $A$ of Proposition~\ref{ex:shifted-obstruction}, put
$D_y:=\{x\in\N:x+y-1\in A\text{ and }xy\in A\}$.
Proposition~\ref{ex:shifted-obstruction} implies that
$\bigcap_{y\in Y}D_y$ is finite for every infinite $Y\subset\N$.
Thus the finite-intersection conclusion of
Proposition~\ref{prop:shifted-finite-intersections} cannot in general
be extended to intersections over an infinite parameter set.

\begin{remark}\label{rem:intermediate}
The set $A$ of Proposition~\ref{ex:shifted-obstruction} does admit the intermediate pattern considered in the
introduction. To see this, take $x_i=3\cdot2^{10i-1}$ and $y_j=2^{10j}$.
For every $i,j$, the fractional part of $\log_2(x_iy_j)$ is
$\log_2(3/2)\in[2/5,3/5]$, so $x_iy_j\in A$. If $j<i$, then
\[
 \frac{x_i+y_j-1}{2^{10i}}\in
 \left[\frac32,\frac32+2^{-10}\right],
\]
which is contained in $[2^{2/5},2^{3/5}]$. Thus
$x_i+y_j-1\in A$ whenever $j<i$.
\end{remark}

\section{Proofs of the unshifted results}\label{sec:unshifted-proof}

The proof of Theorem~\ref{thm:main-unshifted-embedded} is similar to
that of Theorem~\ref{thm:main-shifted-embedded}. The difference is that
we use \cite[Theorem~1.11]{RichterSumsProducts},
which applies to sets of positive $\dtimes$-density and gives estimates
for the unshifted patterns $\{x+y,xy\}$, in place of
\cite[Theorem~1.10]{RichterSumsProducts}. This allows us to prove the
analogue of Proposition~\ref{prop:shifted-finite-intersections} for the unshifted
case. We then apply Lemma~\ref{lem:shifted-depth} and the
infinite-sumset theorem as before.

Richter's theorem \cite[Theorem~1.11]{RichterSumsProducts} requires a
divisible sequence.
A sequence $a_1,a_2,\ldots\in\N$ is \emph{divisible} if, for every
$q\in\N$, we have $q\mid a_j$ for all sufficiently large $j$. The next
lemma shows that the assumption $\dtimes(A)>0$ allows us to choose such a
sequence, together with the logarithmic averages required to apply
Richter's theorem.

\begin{lemma}\label{lem:dtimes-setup}
Let $A\subset\N$ satisfy $\dtimes(A)>0$. Then there exist
$\calN=([N_s])_{s\geq1}$, an increasing sequence
$M_1<M_2<\cdots$, a divisible sequence $(a_j)_{j\geq1}$, and a
separable unital affinely invariant $C^*$-algebra
$\Balg\subset\ell^\infty(\Z)$ containing $1_A$ (extended by zero outside
$\N$), such that $\Balg$
admits logarithmic averages along $\calN$ and iterated affine
correlations along $(\PP\cap[M_t])_{t\geq1}$, and
\begin{equation}\label{eq:dtimes-positive-sequence}
 \delta_\times:=\limsup_{j\to\infty}\Elog_{n\in\calN}1_A(a_jn)>0.
\end{equation}
\end{lemma}

\begin{proof}
By the definition of $\dtimes$, there is $\calN=([N_s])_{s\geq1}$ for which
$\Elog_{n\in\calN}1_A(mn)$ exists for every $m\in\N$ and
\[
 L:=\liminf_{a\to\infty}\sup_{m\in a\N}
 \Elog_{n\in\calN}1_A(mn)>0.
\]
Fix $0<\theta<L$. By the definition of the limit inferior with respect
to divisibility, there is $q_0\in\N$ such that
$\sup_{m\in a\N}\Elog_{n\in\calN}1_A(mn)>\theta$ for every $a\in q_0\N$.
For $j\geq q_0$ we have $j!\in q_0\N$, so we may choose
$a_j\in j!\N$ such that
\[
 \Elog_{n\in\calN}1_A(a_jn)>\theta.
\]
For $j<q_0$, take any $a_j\in j!\N$.
Since $q\mid j!$ whenever $j\geq q$, the sequence $(a_j)$ is
divisible, and
\[
 \limsup_{j\to\infty}\Elog_{n\in\calN}1_A(a_jn)
 \geq\theta>0.
\]

Extend $1_A$ by zero outside $\N$, and let $\Balg$ be the smallest
unital affinely invariant $C^*$-subalgebra of $\ell^\infty(\Z)$
containing $1_A$. It is separable. As in the proof of
Proposition~\ref{prop:shifted-finite-intersections}, we may
pass to a subsequence of $\calN$ so that every function in $\Balg$
has a logarithmic average. A second diagonal argument gives an
increasing sequence $M_1<M_2<\cdots$ along which $\Balg$ admits
iterated affine correlations along $(\PP\cap[M_t])_{t\geq1}$.
The values $\Elog_{n\in\calN}1_A(mn)$ were already defined for
all $m\in\N$, so passing to a subsequence does not change them.
In particular, \eqref{eq:dtimes-positive-sequence} still holds.
\end{proof}

\begin{proposition}\label{prop:unshifted-finite-intersections}
Let $A\subset\N$ satisfy $\dtimes(A)>0$.  Then there is an infinite set $\mathcal Y\subset\N$ such that, for every finite nonempty $F\subset\mathcal Y$, the set
\[
  D_F:=\bigcap_{y\in F}\{x\in\N:x+y\in A\text{ and }xy\in A\}
\]
has positive upper logarithmic density.
\end{proposition}

\begin{proof}
By Lemma~\ref{lem:dtimes-setup}, choose $\calN$, $(M_t)_{t\geq1}$, $(a_j)_{j\geq1}$, $\Balg$, and $\delta_\times>0$ as in \eqref{eq:dtimes-positive-sequence}.  Apply \cite[Theorem~1.11]{RichterSumsProducts} with $Q(y)=y$ and with $0<\varepsilon<\delta_\times^2$.  We obtain $k\in\N$ and $u,v\in\N$ with $u,uv\in\{a_j:j\in\N\}$ such that
\[
  \Elog_{p\in\PP^{*k}}
  \Elog_{n\in\calN}
  1_A(un+vp)1_A(uvpn)
  \geq \delta_\times^2-\varepsilon>0.
\]
For $p\in\PP^{*k}$, put
\[
  e_p(n):=1_A(un+vp)1_A(uvpn),
  \qquad
  \rho(p):=\Elog_{n\in\calN}e_p(n).
\]
The functions $e_p$ belong to $\Balg$, because $\Balg$ is affinely invariant and contains $1_A$.  By Lemma~\ref{lem:positive-average-extraction}, applied with $W=1$ to $\rho$, there are $\eta>0$ and infinitely many $p\in\PP^{*k}$ with $\rho(p)\geq\eta$.

Define
\[
  \Lambda(f):=\Elog_{n\in\calN}f(n)\qquad(f\in\Balg).
\]
The functional $\Lambda$ is positive and satisfies $\Lambda(1)=1$.
Let $q_1,q_2,\ldots$ be distinct elements of $\PP^{*k}$ with
$\rho(q_i)\geq\eta$ for every $i\geq1$.
Applying Lemma~\ref{lem:functional-finite-intersection} to the
idempotents $e_{q_i}$, we obtain an infinite set $I\subset\N$ such that
\[
  \Lambda\left(\prod_{i\in F}e_{q_i}\right)>0
\]
for every finite nonempty $F\subset I$.

Set
\[
  \mathcal Y:=\{vq_i:i\in I\}.
\]
Let $F\subset\mathcal Y$ be finite and nonempty.  Write $F=\{vq_i:i\in J\}$ with $J\subset I$ finite.  The set
\[
  E_J:=\bigcap_{i\in J}\{n\in\N:un+vq_i\in A\text{ and }uvq_i n\in A\}
\]
has positive logarithmic average along $\calN$.  By Lemma~\ref{lem:log-to-banach}, the dilate $uE_J$ has positive upper logarithmic density.  Since
\[
  uE_J\subset D_F,
\]
the set $D_F$ has positive upper logarithmic density.
\end{proof}

\begin{proof}[Proof of Corollary~\ref{cor:main-unshifted-triangular}]
The proof is identical to that of Theorem~\ref{thm:main-triangular},
using Proposition~\ref{prop:unshifted-finite-intersections} in place
of Proposition~\ref{prop:shifted-finite-intersections}.
\end{proof}

\begin{lemma}\label{lem:mixed-depth}
Let $A\subset\N$ satisfy $\dtimes(A)>0$. Let $\ell\geq2$ and
$r_2,\ldots,r_\ell\in\N$. Then there exist a set $B\subset\N$
with $\dlog(B)>0$ and finite sets $F_2,\ldots,F_\ell\subset\N$,
with $|F_i|=r_i$, such that
\begin{equation}\label{eq:mixed-depth-additive}
 B+F_2+\cdots+F_\ell-(\ell-2)\subset A
\end{equation}
and
\begin{equation}\label{eq:mixed-depth-product}
 BF_2\cdots F_\ell\subset A.
\end{equation}
\end{lemma}

\begin{proof}
By Proposition~\ref{prop:unshifted-finite-intersections}, there are
$F_2\subset\N$ with $|F_2|=r_2$ and a set $B_2\subset\N$ with
$\dlog(B_2)>0$ such that
\[
 B_2+F_2\subset A,\qquad B_2F_2\subset A.
\]
If $\ell=2$, take $B=B_2$.

Suppose $\ell\geq3$. By Lemma~\ref{lem:shifted-depth}
applied to $B_2$ with $q=\ell-2$ and sizes
$r_3,\ldots,r_\ell$, indexing the resulting finite sets as
$F_3,\ldots,F_\ell$, there exist a set $B\subset\N$ with
$\dlog(B)>0$ and finite sets $F_3,\ldots,F_\ell$, with
$|F_i|=r_i$, such that
\[
 B+F_3+\cdots+F_\ell-(\ell-2)\subset B_2,
 \qquad BF_3\cdots F_\ell\subset B_2.
\]
Consequently,
\[
 \begin{aligned}
 B+F_2+\cdots+F_\ell-(\ell-2)&\subset B_2+F_2\subset A,\\
 BF_2\cdots F_\ell&\subset B_2F_2\subset A.
 \end{aligned}
\]
\end{proof}

\begin{proof}[Proof of Theorem~\ref{thm:main-unshifted-embedded}]
By Lemma~\ref{lem:mixed-depth} applied to $A$ with all sizes equal
to $r$, choose a set $B\subset\N$ with $\dlog(B)>0$ and finite sets
$F_2,\ldots,F_\ell\subset\N$, with $|F_i|=r$, satisfying
\eqref{eq:mixed-depth-additive} and \eqref{eq:mixed-depth-product}.
Since $d^*(B)\geq\dlog(B)>0$, Theorem~\ref{thm:infinite-sumset-input}
gives infinite sets $C_1,\ldots,C_m\subset\N$ with
\[
 C_1+\cdots+C_m\subset B.
\]
Choose $c_i\in C_i$ for $2\leq i\leq m$. Also choose integers
$h_{\ell+1},\ldots,h_m$ such that
\[
 \sum_{i=\ell+1}^m h_i=-(\ell-2).
\]
This is possible by the hypothesis on $m$ and $\ell$: if $\ell=2$, take
all $h_i=0$ (when $m=2$, the sum is empty); if $\ell<m$, take
$h_{\ell+1}=-(\ell-2)$ and $h_i=0$ for $i>\ell+1$.
Set
\[
 X_1:=C_1+\sum_{i=2}^m c_i,
 \qquad
 X_i:=\begin{cases}
  (F_i+C_i-c_i)\cap\N,&2\leq i\leq\ell,\\
  (h_i+C_i-c_i)\cap\N,&\ell<i\leq m,
 \end{cases}
\]
and put $Y_i:=F_i$ for $2\leq i\leq\ell$.
As $c_i\in C_i$, we have $Y_i\subset X_i$. All $X_i$ are
infinite since the $C_i$ are infinite.

Expanding the definitions gives
\[
 \begin{aligned}
 X_1+\cdots+X_m
 &\subset C_1+\cdots+C_m+F_2+\cdots+F_\ell
       +\sum_{i=\ell+1}^m h_i\\
 &\subset B+F_2+\cdots+F_\ell-(\ell-2)\subset A.
 \end{aligned}
\]
Finally, $X_1\subset C_1+\cdots+C_m\subset B$, and hence
\[
 X_1Y_2\cdots Y_\ell\subset BF_2\cdots F_\ell\subset A.\qedhere
\]
\end{proof}

\begin{remark}\label{rem:unshifted-limitations}
The proof of Theorem~\ref{thm:main-unshifted-embedded} does not give the
case $m=\ell\geq3$. After the first unshifted step, the set to which
Lemma~\ref{lem:shifted-depth} is applied has positive upper logarithmic
density, but not necessarily positive $\dtimes$-density. The later steps
introduce the term $-(\ell-2)$ in \eqref{eq:mixed-depth-additive}. When
$m>\ell$, we can cancel this shift by choosing a suitable translate of
$X_{\ell+1}$, which does not appear in the product. When $m=\ell\geq3$,
there is no such extra set.
\end{remark}

\section{Proof of Theorem~\ref{thm:main-three-point-embedded}}\label{sec:three-point-proof}

The proof of Theorem~\ref{thm:main-three-point-embedded} is similar to
that of Theorem~\ref{thm:main-unshifted-embedded} when $\ell=2$:
we first obtain positive finite intersections, then apply the
infinite-sumset theorem. We use the three-point correlation estimate
of Richter and Tsinas \cite[Proposition~4.1]{RichterTsinas2026},
which gives a positive average over $a$ and $t$, with an inner
shift-invariant mean over $n$. We first fix $a$ while retaining infinitely
many $t$ with positive inner correlation.

We recall the sets used in the definition of $d^\diamond$.
A polynomial Bohr$_0$ set of degree at most one is a set of the form
\[
 \bigl\{t\in\N:|\lambda_i^{P_i(t)}-1|\leq\varepsilon_i
       \text{ for }1\leq i\leq\kappa\bigr\},
\]
where $\kappa\in\N$, $|\lambda_i|=1$, $\varepsilon_i>0$, and each
$P_i\in\Z[t]$ is nonconstant, of degree at most one, and satisfies
$P_i(0)=0$ \cite[Definition~1.4]{RichterTsinas2026}.
These are the usual Bohr$_0$ sets, since $P_i(t)=c_it$.
The family $\PB$ is closed under finite intersections. For a bounded
real-valued function $h$ on $\PB$, the limit superior in the definition
of $d^\diamond$ is
\[
 \limsup_{B\in\PB}h(B)
 :=\inf_{D\in\PB}\sup_{C\in\PB}h(C\cap D),
\]
as in \cite[Definition~1.5]{RichterTsinas2026}.

The following proposition is the analogue of
Propositions~\ref{prop:shifted-finite-intersections}
and~\ref{prop:unshifted-finite-intersections}. Here the finite
intersections also require $x\in A$ and have positive upper Banach density.

\begin{proposition}\label{prop:three-point-finite-intersections}
Let $A\subset\N$ satisfy $d^\diamond(A)>0$. Then there is an infinite set
$\mathcal Y\subset\N$ such that, for every finite nonempty
$F\subset\mathcal Y$, the set
\[
 D_F:=\bigl\{x\in A:x+F\subset A\text{ and }
                xy^s\in A\text{ for all }y\in F\bigr\}
\]
has positive upper Banach density.
\end{proposition}

\begin{proof}
Put $\delta=d^\diamond(A)>0$. Let $\Aalg\subset\ell^\infty(\N)$
be the smallest unital $C^*$-subalgebra containing $1_A$ that is
invariant under the shift $f\mapsto f(\cdot+1)$ and the dilations
$f\mapsto f(m\,\cdot)$, $m\in\N$. It is separable, being generated by
the countable family of functions $n\mapsto1_A(mn+h)$ with $m\in\N$ and
$h\geq0$. As in the proof of
\cite[Theorem~1.1]{RichterTsinas2026}, by
\cite[Lemma~2.7 and Proposition~3.1]{RichterTsinas2026}
the restriction of $\beta$ to $\Aalg$ is an ergodic shift-invariant
mean, and there exist an ergodic measure-preserving system
$(Z,\mu,T)$, with $Z$ a compact metric space, and an isometric
$C^*$-isomorphism $\Psi:\Aalg\to C(Z)$ such that
\[
 \beta(f)=\int_Z\Psi(f)\,d\mu
 \quad\text{and}\quad
 \Psi\bigl(f(\cdot+h)\bigr)=\Psi(f)\circ T^h
 \qquad(f\in\Aalg,\ h\geq0).
\]
For a function $H$ on $Z$ and $h\geq0$ we write $T^hH:=H\circ T^h$.
For $t\in\N$, put
\[
 f_t(n):=1_A(t^s n),\qquad H_t:=\Psi(f_t).
\]
Then $0\leq H_t\leq1$, and
\[
 \int_Z H_t\,d\mu=\beta(f_t).
\]
\cite[Proposition~4.1]{RichterTsinas2026} requires an invertible ergodic
system. We therefore pass to the natural extension of $(Z,\mu,T)$
and lift the functions $H_t$, as in the proof of
\cite[Theorem~1.1]{RichterTsinas2026}.
The new system is invertible and ergodic, and lifting preserves the
integrals of the functions and of their products with forward
translates. We retain the notation $(Z,\mu,T)$ and $H_t$.
Consequently,
\[
 \delta=\limsup_{B\in\PB}
   \gamma_B\left(t\mapsto\int_Z H_t\,d\mu\right).
\]

For $a,t\in\N$ with $a^{s+1}\mid t$, write
\[
 R(a,t):=\int_Z H_a\cdot T^{t/a^{s+1}}H_a\cdot H_t\,d\mu.
\]
Since $f_a(n+t/a^{s+1})=1_A(a^sn+t/a)$, the properties of $\Psi$ give
\begin{equation}\label{eq:rt-correspondence}
 R(a,t)=\beta\bigl(n\mapsto1_A(a^s n)\,
            1_A(a^s n+t/a)\,1_A(t^s n)\bigr).
\end{equation}

Apply \cite[Proposition~4.1]{RichterTsinas2026} with $k=1$, $P(y)=y$ and
$0<\varepsilon<\delta^4$. (Recall that a F\o lner sequence in $\N$ is a
sequence $(\Phi_M)_{M\geq1}$ of finite nonempty subsets of $\N$ with
$|(\Phi_M+1)\triangle\Phi_M|/|\Phi_M|\to0$.) It gives sets
$(W_j)_{j\geq1}$ in $\PB$ and a F\o lner sequence
$(\Phi_M)_{M\geq1}$ such that, writing
\[
 \mathcal R(j_2,M_2,j_1,M_1):=\mathbb E_{a\in W_{j_2}\cap\Phi_{M_2}}
  \mathbb E_{t\in W_{j_1}\cap\Phi_{M_1}}R(a,t),
\]
we have
\begin{equation}\label{eq:rt-average}
 \lim_{j_2\to\infty}\lim_{M_2\to\infty}
  \lim_{j_1\to\infty}\lim_{M_1\to\infty}
  \mathcal R(j_2,M_2,j_1,M_1)
  \geq\delta^4-\varepsilon>0,
\end{equation}
where all the limits exist. The same proposition ensures that
$a^{s+1}\mid t$ whenever $a\leq j_1$ and $t\in W_{j_1}$.
In particular, after fixing the outer finite set of values of $a$,
the correlations in \eqref{eq:rt-average} are defined for all
sufficiently large $j_1$.

Choose $0<c<\delta^4-\varepsilon$.
By \eqref{eq:rt-average}, we can fix $j_2,M_2$ so that the finite
nonempty set $S=W_{j_2}\cap\Phi_{M_2}$ satisfies
\[
 \lim_{j_1\to\infty}\lim_{M_1\to\infty}
 \mathbb E_{a\in S}\mathbb E_{t\in W_{j_1}\cap\Phi_{M_1}}
 R(a,t)>c.
\]
Since $S$ is finite, we can then fix $j_1$ sufficiently large
that $a^{s+1}\mid t$ for every $a\in S$ and $t\in W_{j_1}$, and such that
\begin{equation}\label{eq:rt-fixed-S}
 \lim_{M_1\to\infty}
 \mathbb E_{a\in S}\mathbb E_{t\in W_{j_1}\cap\Phi_{M_1}}
 R(a,t)>c.
\end{equation}
For every sufficiently large $M_1$, the average over $a\in S$ in
\eqref{eq:rt-fixed-S} exceeds $c$, so some $a\in S$ satisfies
$\mathbb E_{t\in W_{j_1}\cap\Phi_{M_1}}R(a,t)>c$. Since $S$ is finite,
some $a_0\in S$ does so for infinitely many $M_1$, and hence
\[
 \limsup_{M_1\to\infty}
 \mathbb E_{t\in W_{j_1}\cap\Phi_{M_1}}
 R(a_0,t)\geq c.
\]
Every weak$^*$ limit point of the averages over $\Phi_{M_1}$ is a
shift-invariant mean. By \cite[Remark~1.6]{RichterTsinas2026},
$\nu(1_{W_{j_1}})=d(W_{j_1})>0$ for every shift-invariant mean $\nu$.
Consequently,
\[
 \liminf_{M_1\to\infty}
 \frac{|W_{j_1}\cap\Phi_{M_1}|}{|\Phi_{M_1}|}>0.
\]
Since $|\Phi_{M_1}|\to\infty$, it follows that
$|W_{j_1}\cap\Phi_{M_1}|\to\infty$. If only finitely many, say $K$,
elements $t\in W_{j_1}$ satisfied $R(a_0,t)\geq c/2$, then, as
$0\leq R\leq1$,
\[
 \mathbb E_{t\in W_{j_1}\cap\Phi_{M_1}}R(a_0,t)
 \leq\frac c2+\frac{K}{|W_{j_1}\cap\Phi_{M_1}|},
\]
whose limit superior is at most $c/2<c$. Hence there are infinitely many
$t\in W_{j_1}$ such that $R(a_0,t)\geq c/2$.
All these $t$ are divisible by $a_0^{s+1}$.

For each such $t$, put $y=t/a_0$ and
\[
 e_y(n):=1_A(a_0^s n)\,1_A(a_0^s n+y)\,
                  1_A(a_0^sny^s).
\]
The values of $y$ are distinct, and since $t^s=a_0^sy^s$,
\eqref{eq:rt-correspondence} gives $\beta(e_y)=R(a_0,t)\geq c/2$.
Let $y_1,y_2,\ldots$ be distinct such values of $y$, and apply
Lemma~\ref{lem:functional-finite-intersection} to the idempotents
$e_{y_i}$ in $\ell^\infty(\N)$, with the positive functional $\beta$.
Letting $\mathcal Y:=\{y_i:i\in I\}$ for the resulting infinite set
$I\subset\N$, we obtain
\[
 \beta\left(\prod_{y\in F}e_y\right)>0
 \qquad(\varnothing\neq F\subset\mathcal Y\text{ finite}).
\]
For such an $F$, let
\[
 E_F:=\{n\in\N:e_y(n)=1\text{ for all }y\in F\}.
\]
Then $\beta(1_{E_F})>0$. By shift invariance, for every $N\in\N$,
\[
 \beta(1_{E_F})
 =\beta\left(n\mapsto\frac1N\sum_{h=0}^{N-1}1_{E_F}(n+h)\right)
 \leq\sup_{M\geq0}
  \frac{|E_F\cap\{M+1,\ldots,M+N\}|}{N}.
\]
Thus $d^*(E_F)>0$. Since $d^*(uE)\geq d^*(E)/u$ for every $u\in\N$ and
$E\subset\N$, the set $a_0^sE_F$ has positive upper Banach density. As
\[
 a_0^sE_F\subset D_F,
\]
we conclude that $d^*(D_F)>0$.
\end{proof}

\begin{proof}[Proof of Theorem~\ref{thm:main-three-point-embedded}]
By Proposition~\ref{prop:three-point-finite-intersections}
applied to $A$, choose a finite set $F\subset\N$ with $|F|=r$
and a set $B\subset\N$ with $d^*(B)>0$ such that
\[
 B\subset A,\qquad B+F\subset A,
 \qquad\{by^s:b\in B,\ y\in F\}\subset A.
\]
By Theorem~\ref{thm:infinite-sumset-input}, there exist infinite
sets $C_1,\ldots,C_m\subset\N$ with
\[
 C_1+\cdots+C_m\subset B.
\]
Choose $c_i\in C_i$ for $2\leq i\leq m$ and set
\[
 X_1:=C_1+\sum_{i=2}^m c_i,\qquad
 X_2:=(F+C_2-c_2)\cap\N,
\]
\[
 X_i:=(C_i-c_i)\cap\N\quad(3\leq i\leq m),
 \qquad Y_2:=F.
\]
Each $X_i$ is infinite, and $Y_2\subset X_2$ since $c_2\in C_2$.
Moreover,
\[
 X_1\subset C_1+\cdots+C_m\subset B\subset A,
\]
\[
 X_1+\cdots+X_m\subset C_1+\cdots+C_m+F
 \subset B+F\subset A,
\]
and
\[
 \{xy^s:x\in X_1,\ y\in Y_2\}
 \subset\{by^s:b\in B,\ y\in F\}\subset A.\qedhere
\]
\end{proof}

\section*{Acknowledgements}
The author thanks his advisor, Joel Moreira, for valuable feedback during the development of this work, and Jovan Andreevski for the construction in Proposition~\ref{ex:shifted-obstruction}.

The author is supported by the Warwick Mathematics Institute Centre for Doctoral Training and gratefully acknowledges support from the EPSRC Frontier Research Guarantee grant EP/Y014030/1.

\section*{Declaration of Generative AI use}

During the preparation of this work the author used Claude (Anthropic) and ChatGPT (OpenAI)
for help in editing, reviewing and literature search. The author reviewed and edited the final version and takes full
responsibility for the content of the publication.

\end{document}